\documentclass[12pt,a4paper]{amsart}
\usepackage[utf8]{inputenc}
\usepackage[T1]{fontenc}
\usepackage[english]{babel}
\usepackage{amsmath}
\usepackage{amsfonts}
\usepackage{amssymb}
\usepackage{amsthm}
\usepackage{mathtools}
\usepackage{tabularx}
\usepackage{adjustbox}
\usepackage{graphicx}
\usepackage{tikz}
\usetikzlibrary{calc}
\usetikzlibrary{patterns.meta}

\usepackage{fullpage}
\usepackage{indentfirst}
\usepackage{fancyvrb}
\usepackage{comment}
\usepackage{lmodern}
\usepackage{xcolor}
\usepackage{listings}
\usepackage{url}
\usepackage{float}
\usepackage{diagbox}
\usepackage{hyperref}
\numberwithin{equation}{section}

\theoremstyle{plain}
\newtheorem{thm}{Theorem}[section]

\newtheorem{lm}[thm]{Lemma}

\theoremstyle{definition}
\newtheorem{df}[thm]{Definition}

\theoremstyle{case}
\newtheorem{case}{Case}
\counterwithin*{case}{thm}

\theoremstyle{remark}
\newtheorem{re}[thm]{Remark}

\DeclareRobustCommand{\svdots}{%
  \vbox{%
    \baselineskip=0.33333\normalbaselineskip
    \lineskiplimit=0pt
    \hbox{.}\hbox{.}\hbox{.}%
    \kern-0.2\baselineskip
  }%
}

\makeatletter
\let\@@pmod\pmod
\DeclareRobustCommand{\pmod}{\@ifstar\@pmods\@@pmod}
\def\@pmods#1{\mkern4mu({\operator@font mod}\mkern 6mu#1)}
\makeatother

\title{Partitions with parts outside a finite set}

\author{Krystian Gajdzica}

\address{Theoretical Computer Science Department \\ Faculty of Mathematics and Computer Science\\ Jagiellonian University\\ Łojasiewicza 6\\ 30-348 Kraków\\ Poland}
\email{krystian.gajdzica@uj.edu.pl}



\begin{document}

\setlength{\parindent}{10mm}

\begin{abstract}
Let $A=\{a_1,a_2,\ldots,a_k\}$ be a finite set of positive integers.
In this paper, we investigate the asymptotic behavior of the partition function $p_{\bar{A}}(n)$ that counts those partitions of $n$ whose parts belong to $\mathbb{N}_+\setminus A$. We show that
$$p_{\bar{A}}(n)\sim\tfrac{\pi^k\prod_{i=1}^ka_i}{4\sqrt{3}\cdot6^{\frac{k}{2}}}\,
n^{-\frac{k}{2}-1}\exp\left(\pi\sqrt{\tfrac{2n}{3}}\right),\qquad\text{as }n\to\infty.$$
Furthermore, we deduce that the function $p_{\bar{A}}(n)$ abides by Benford's Law.
\end{abstract}

\maketitle

\section{Introduction}

Let us recall that a partition $\lambda=(\lambda_1,\lambda_2,\ldots,\lambda_r)$ of an integer $n$ is any non-increasing sequence of positive integers whose sum is $n$. Elements $\lambda_i$ are called parts of the partition $\lambda$. Further, the partition function $p(n)$ is the number of all partitions of $n$.

The theory of integer partitions plays important roles in mathematics and natural sciences. Its story goes back to Euler, who, among other things, derived the generating function of the partition function, i.e.
$$\sum_{n=0}^\infty p(n)x^n=\prod_{n=1}^\infty\frac{1}{1-x^n},$$
and showed that the number of partitions of $n$ into distinct parts is equinumerous with the number of partitions of $n$ into odd parts. For a gentle introduction to the topic, we refer the reader to Andrews' classic books \cite{Andrews1, Andrews2}.

In 1918, Hardy and Ramanujan \cite{HardyRamanujan} derived the asymptotic formula for the partition function stating that
$$
p(n)\sim
\frac{1}{4\sqrt{3}n}
\exp\!\left(\pi\sqrt{\tfrac{2}{3}n}\right),
\hspace{0.5cm}\text{as }n\to\infty.
$$

In this note, we present the analogous result for the function $p_{\bar{A}}(n)$. More accurately, let $A=\{a_1,a_2,\ldots,a_k\}$ be a finite set of positive integers. The function $p_{\bar{A}}(n)$ enumerates those partitions of $n$ whose parts belong to $\mathbb{N}_+\setminus A$. For example, $p_{\bar{\{1\}}}(n)$ is the so-called non-unitary partition function, i.e. the number of partitions of $n$ into parts at least $2$. It turns out that the asymptotic of $p_{\bar{\{1\}}}(n)$  is well-known, e.g. see \cite[Equation (1.2)]{Sills}. In particular, we have that
$$
p_{\bar{\{1\}}}(n)\sim
\frac{\pi}{12\sqrt{2}n^{\frac{3}{2}}}
\exp\!\left(\pi\sqrt{\tfrac{2}{3}n}\right),
\hspace{0.5cm}\text{as }n\to\infty.
$$

Our main goal is to generalize the above and prove the following.

\begin{thm}\label{thm:p_A asym}
	Let $A=\{a_1,a_2,\ldots,a_k\}$ be a finite set of positive integers. Then, we have
	$$
	p_{\bar{A}}(n)\sim\tfrac{\pi^k\prod_{i=1}^ka_i}{4\sqrt{3}\cdot6^{\frac{k}{2}}}\,
	n^{-\frac{k}{2}-1}\exp\left(\pi\sqrt{\tfrac{2n}{3}}\right),\qquad\text{as }n\to\infty.
	$$
\end{thm}

In order to do that we use a form of Ingham's Tauberian Theorem obtained by Bringmann, Jennings--Shaffer and Mahlburg \cite[Theorem 1.1]{BringmannJenningsShafferMahlburg2021}. At this point, it is worth pointing out that Theorem \ref{thm:p_A asym} can be also deduced from Almkvist's general result concerning the number of partitions with parts outside the finite set, see \cite{GA}.

Moreover, we prove that $p_{\bar{A}}(n)$ satisfies the so-called Benford’s Law. More precisely, let us assume that $\left(a_n\right)_{n\geq1}$ is a~sequence of integers and define 
\begin{align*}
	B_a(f,b;x):=\frac{|\{1\leq n\leq  x: a_n\text{ in base } b \text{ begins with the string }f\}|}{x}.
\end{align*}
In this setting, we say that the sequence $(a_n)_{n\geq1}$ obeys \emph{Benford's Law} if for every string of digits $f$ in base $b\geq 2$ we have that

$$
\lim_{x\to\infty}B_a(f,b;x)=\log_b(f+1)-\log_b(f),
$$
where $f$ is interpreted as an integer in base $b$, i.e. if $f=f_0f_1\cdots f_{m-1}$ has $m$ digits belonging to $\{0,1,\ldots,b-1\}$ with $f_0\neq 0$, then
$$
f=f_0 b^{m-1}+f_1 b^{m-2}+\cdots+f_{m-1}.
$$


It turns out that various partition statistics satisfy Benford's Law. For example, Anderson, Rolen and Stoehr \cite{ARS} verified that property for the partition function $p(n)$. Douglass and Ono \cite{DO} obtained analogues result for the plane partition function (see, also \cite{Luca}). Gajdzica, Visser and Zakarczemny \cite{GVZ2026} showed that the rectangle partition function $p(2,n)$ obeys Benford's Law in every base $b$. On the other hand, we prove the following. 


\begin{thm}\label{thm:Benford}
	For each finite set of positive integers $A=\{a_1,a_2,\ldots,a_k\}$ the function $p_{\bar{A}}(n)$ satisfies Benford's Law in every base $b\geq2$.
\end{thm}

This paper is organized as follows. Section $2$ contains some conventions, definitions and auxiliary results used throughout the paper. In Section $3$, we prove Theorem \ref{thm:p_A asym}. Finally, Section $4$ is devoted to the proof of Theorem \ref{thm:Benford}.

\section{Prelinminaries}

In this paper we use the following notions. The set of positive integers is denoted by $\mathbb{N}_+$. For the definitions of a partition, the partition function, the function $p_{\bar{A}}(n)$ and Benford's Law we refer the reader to Introduction.  Further, for a finite fixed set of positive integers $A$, we set $$P_{\bar{A}}(n):=\{\lambda : \lambda \text{ is a partition of }n\text{ with parts outside }A\}.$$ 

Now, let us recall that the Dedekind eta function $\eta(\tau)$ is defined on the upper half-plane $\mathbb{H}=\{\tau:\operatorname{Im}(\tau)>0\}$ by the equation
\begin{align*}
	\eta(\tau):=e^{\pi i\tau/12}\prod_{n=1}^\infty\left(1-e^{2\pi in\tau}\right).
\end{align*}

In particular, it satisfies the following transformation formula

\begin{align}\label{eq:transformation}
\eta\left(-\tfrac1\tau\right)
=
\sqrt{-i\tau}\,\eta(\tau),
\end{align}
where the branch of the square root is chosen in such a way that $\sqrt{-i\tau}=1$ when $\tau=i$. 

More information concerning the Dedekind eta function can be found in Apostol's book \cite[Chapter 3]{ApostolModularFunctions}.

In order to prove Theorem \ref{thm:p_A asym}, we also need a few auxiliary results. 
First, we recall a form of Ingham's Tauberian theorem \cite{Ingham1941} due to Bringmann, Jennings--Shaffer and Mahlburg; see \cite[Theorem~1.1]{BringmannJenningsShafferMahlburg2021}. 

\begin{thm}\label{thm: BJSM}
Suppose that $B(x)=\sum_{j=0}^\infty b_jx^j$ is a power series with non-negative real coefficients and radius of convergence at least one. Let $\lambda,\gamma>0$ and $\alpha,\beta\in\mathbb{R}$. Suppose that
\begin{align*}
B(e^{-t})
&\sim
\lambda
\left(\log\frac1t\right)^\alpha
t^\beta
\exp\left(\frac{\gamma}{t}\right),
\qquad\text{as }t\to0^+,\\
B(e^{-z})
&=
O\left(
\left(\log\frac1{|z|}\right)^\alpha
|z|^\beta
\exp\left(\frac{\gamma}{|z|}\right)
\right),
\qquad\text{as }z\to0,
\end{align*}
where $z=x+iy$, $x,y\in\mathbb{R}$, $x>0$, and the second estimate holds in every region of the~form $|y|\le \Delta x$ with $\Delta>0$. Then
$$
\sum_{k=0}^n b_k
\sim
\frac{
\lambda\gamma^{\frac{\beta}{2}-\frac{1}{4}}(\log n)^\alpha
}{
2^{\alpha+1}\sqrt{\pi}\,
n^{\frac{\beta}{2}+\frac{1}{4}}
}
\exp\left(2\sqrt{\gamma n}\right),
\qquad\text{as }n\to\infty.
$$
Furthermore, if the sequence $(b_n)_{n\geq0}$ is weakly increasing, then
$$
b_n
\sim
\frac{
\lambda\gamma^{\frac{\beta}{2}+\frac{1}{4}}(\log n)^\alpha
}{
2^{\alpha+1}\sqrt{\pi}\,
n^{\frac{\beta}{2}+\frac{3}{4}}
}
\exp\left(2\sqrt{\gamma n}\right),
\qquad\text{as }n\to\infty.
$$
\end{thm}

Except Theorem \ref{thm: BJSM}, we also take advantage of the following observation.

\begin{lm}\label{lm:non-decrasing}
	Let $A=\{a_1,a_2,\ldots,a_k\}$ be fixed with $a_1<a_2<\cdots<a_k$. Then, the function $p_{\bar{A}}(n)$ is non-decreasing for every $n> a_k^2(a_k-1)$.
	
	Moreover, if $1\not\in A$, then $p_{\bar{A}}(n)$ is strictly increasing for $n>a_k$.
\end{lm}
\begin{proof}
	For the sake of convenience, we divide our reasoning into two separate cases.
	\begin{case}
		First, let us assume that $1\not\in A$. In such a setting, if $(\lambda_1,\lambda_2,\ldots,\lambda_r)\in P_{\bar{A}}(n)$, then $(\lambda_1,\lambda_2,\ldots,\lambda_r,1)\in P_{\bar{A}}(n+1)$ gives the required injective mapping. Moreover, for every $n>a_k$ one has $(n)\in P_{\bar{A}}(n)$. Hence, we get that the function $p_{\bar{A}}(n)$ is non-decreasing for each positive integer $n$ and strictly increasing for all $n>a_k$.
	\end{case}
	\begin{case}
		Now, let $1\in A$ and $n> a_k^2(a_k-1)$. In this setting we define an injection mapping $\Phi:P_{\bar{A}}(n)\to P_{\bar{A}}(n+1)$ via the following procedure. 
		
		If $\lambda=(\lambda_1,\lambda_2,\ldots,\lambda_r)\in P_{\bar{A}}(n)$ and $\lambda_1\neq a_i-1$ for every $1\leq i \leq k$, then $\Phi(\lambda)=(\lambda_1+1,\lambda_2,\ldots,\lambda_r)\in P_{\bar{A}}(n+1)$.
		
		On the other hand, if $\lambda=(\lambda_1,\lambda_2,\ldots,\lambda_r)\in P_{\bar{A}}(n)$ and $\lambda_1= a_i-1$ for some $1\leq i \leq k$, then there is a number $2\leq j\leq a_i-1$ that occurs at least $2a_k+1$ times as a part in $\lambda$. Indeed, if every number $j\in\{1,2,\ldots,a_k-1\}$ appears exactly $2a_k$ times as a part in $\lambda$, then $\lambda$ is a partition of $a_k^2(a_k-1)$. However, we have that $n>a_k^2(a_k-1)$, contradiction. Therefore, let $s$ be the largest number of the above property, and $\lambda_{t},\lambda_{t+1},\ldots,\lambda_{t+u}$ be its corresponding parts in $\lambda$. Then, we put $\Phi(\lambda)=(a_ks,a_ks,\lambda_1+s+1,\lambda_2,\ldots,\lambda_{t-1},\lambda_{t+2a_k+1},\lambda_{t+2a_k+2},\ldots,\lambda_r)$. In other words, we replace $2a_k$ parts of size $s$ by two parts of size $a_ks$. Moreover, we replace another part of size $s$ and $\lambda_1$ by the part $\lambda_1+s+1$. That is a valid transformation, which follows from the observations that $2a_k\leq sa_k\in A$ and $a_k<\lambda_1+s+1\leq a_k-1+a_k-1+1<2a_k$. In contrast to the previous paragraph, the image of $\lambda$ does not contain a unique largest part in this situation.
		
		It is visible that $\Phi$ is well-defined and injective, which ends the proof.
	\end{case}
\end{proof}

Now, we are in the position to proceed to the main part of the paper.

\section{Proof of Theorem \ref{thm:p_A asym}}

In this section, we exhibit the proof of Theorem \ref{thm:p_A asym}. In order to to that, we apply the auxiliary results from Preliminaries.


\begin{proof}[Proof of Theorem \ref{thm:p_A asym}]
	Let $F_{\bar{A}}(x)=\sum_{n=0}^{\infty}p_{\bar{A}}(n)x^n$. It is well known that $$F_{\bar{A}}(x)=F(x)\prod_{i=1}^{k}(1-x^{a_i}),$$ where $F(x)$ is the generating function of the partition function. Now, let us apply the transformation formula for the Dedekind $\eta$ function (Equation \eqref{eq:transformation})  with $\tau=\frac{iz}{2\pi}.$
	We have that 
	
	\begin{align*}
		\eta\left(\frac{2\pi i}{z}\right)=\sqrt{\frac{z}{2\pi}}\,\eta\left(\frac{iz}{2\pi}\right),
	\end{align*}
	where the principal branch of the square root is used. In particular, it implies that
	$$
	\eta\left(\tfrac{2\pi i}{z}\right)
	=
	\exp\left(-\tfrac{\pi^2}{6z}\right)
	\prod_{n=1}^\infty
	\left(1-\exp\left(-\tfrac{4\pi^2n}{z}\right)\right).
	$$
	Let $\Delta>0$ be fixed and assume that
	$
	\operatorname{Re}z>0,
	\
	|\operatorname{Im}z|
	\le 
	\Delta\operatorname{Re}z.
	$ Then
	$
	\operatorname{Re}\frac1z
	=
	\frac{\operatorname{Re}z}{|z|^2}
	\geq
	\frac{1}{(1+\Delta^2)\operatorname{Re}z}
	$
	and $\lim\limits_{z\to0} \frac{1}{(1+\Delta^2)\operatorname{Re}z}
	=\infty$. Hence, we have that
	$$
	0\le \sum_{n=1}^\infty\left|\exp\left(-\frac{4\pi^2n}{z}\right)\right|\le\frac{\exp\left(-4\pi^2\operatorname{Re}\frac1z\right)}{1-\exp\left(-4\pi^2\operatorname{Re}\frac1z\right)},
	$$
	where $ \lim\limits_{z\to0}\frac{
		\exp\left(-4\pi^2\operatorname{Re}\frac1z\right)
	}{
		1-\exp\left(-4\pi^2\operatorname{Re}\frac1z\right)}=0.$ In particular, it implies that
	$$
	\lim\limits_{z\to0}\prod_{n=1}^\infty
	\left(1-\exp\left(-\frac{4\pi^2n}{z}\right)\right)
	=1
	$$
	uniformly in the considered region. The transformation formula gives
	$$
	\prod_{n=1}^\infty\frac{1}{1-\exp{(-nz)}}=\sqrt{\tfrac{z}{2\pi}}\,
	\exp\left(\tfrac{\pi^2}{6z}-\tfrac{z}{24}\right)
	\prod_{n=1}^\infty
	\frac{1}{
		1-\exp\left(-\frac{4\pi^2n}{z}\right)
	}.
	$$
	Consequently, we obtain that
	\begin{equation}
		\prod_{n=1}^\infty\frac{1}{1-\exp{(-nz)}}
		\sim
		\sqrt{\tfrac{z}{2\pi}}\,
		\exp\left(\tfrac{\pi^2}{6z}\right)
	\end{equation}
	uniformly as $z\to0$ in the region
	$
	\operatorname{Re}z>0,
	|\operatorname{Im}z|
	\le
	\Delta\operatorname{Re}z.
	$ Further, we have that
	$
	1-e^{-a_iz}\sim a_iz$ for every $1\leq i\leq k$.
	It implies that
	$$
	F_{\bar{A}}(e^{-z})
	\sim\sqrt{\tfrac{z}{2\pi}}\,
	\exp\left(\tfrac{\pi^2}{6z}\right)\prod_{i=1}^ka_iz=\sqrt{\frac{1}{2\pi}}\prod_{i=1}^ka_iz^{k+1/2}\exp\left(\tfrac{\pi^2}{6z}\right)
	$$
	uniformly in the region
	$
	\operatorname{Re}z>0,
	|\operatorname{Im}z|
	\le
	\Delta\operatorname{Re}z.
	$

	We know that $p_{\bar{A}}(0)=1$ and the values of $p_{\bar{A}}(i)$ are non-negative for every $i\leq a_k^2(a_k-1)$. Since we want to apply Theorem~\ref{thm: BJSM}, one needs to modify $F_{\bar{A}}(x)$ slightly. More precisely, let us set
	\begin{align*}
		\tilde{F}_{\bar{A}}(x)=F_{\bar{A}}(x)-\sum_{n=0}^{a_k^2(a_k-1)}p_{\bar{A}}(n)x^n.
	\end{align*}
	Now, Lemma \ref{lm:non-decrasing} asserts that $p_{\bar{A}}(n)\leq p_{\bar{A}}(n+1)$ for every $n> a_k^2(a_k+1)$. In particular, it implies that the coefficients of $\tilde{F}_A(x)$ are non-negative and non-decreasing. Furthermore, the above discussion points out that 
	$$\tilde{F}_A(x)\sim\sqrt{\frac{1}{2\pi}}\prod_{i=1}^ka_iz^{k+1/2}\exp\left(\tfrac{\pi^2}{6z}\right)$$
	uniformly as $z\to0$ in the region. That observation together with the inequality
	$$\left|\exp\left(\frac{\pi^2}{6z}\right)\right|
	=\exp\left(\frac{\pi^2}{6}\operatorname{Re}\frac1z\right)\leq\exp\left(\frac{\pi^2}{6|z|}\right)$$
	ensures that 
	$$
	\tilde{F}_A(e^{-z})
	=
	O\left(
	|z|^{k+\frac{1}{2}}
	\exp\left(\tfrac{\pi^2}{6|z|}\right)
	\right).
	$$
	Thus, the assumptions of Theorem~\ref{thm: BJSM} are satisfied with
	$
	\lambda=\sqrt{\frac{1}{2\pi}}\prod_{i=1}^ka_i,
	\
	\alpha=0,
	\
	\beta=k+\frac{1}{2},
	\
	\gamma=\frac{\pi^2}{6}.
	$
	Since the coefficient of $x^n$ in $\tilde{F}_{\bar{A}}(x)$ equals $p_{\bar{A}}(n)$ for every $n>a_k^2(a_k-1)$, Theorem~\ref{thm: BJSM} gives
	$
	p_{\bar{A}}(n)
	\sim
	\frac{\lambda}{2\sqrt\pi}\,
	\gamma^{\frac{\beta}{2}+\frac{1}{4}}
	n^{-\frac{\beta}{2}-\frac{3}{4}}
	\exp\left(2\sqrt{\gamma n}\right).
	$
	Therefore,
	$$
	p_{\bar{A}}(n)
	\sim
	\tfrac{\pi^k\prod_{i=1}^ka_i}{4\sqrt{3}\cdot6^\frac{k}{2}}\,
	n^{-\frac{k}{2}-1}
	\exp\left(\pi\sqrt{\tfrac{2n}{3}}\right)\qquad\text{as }n\to\infty.
	$$
\end{proof}

\section{Proof of Theorem \ref{thm:Benford}}


Now, our goal is to show that the function $p_{\bar{A}}(n)$ obeys Benford's Law. In order to do that, we apply Theorem \ref{thm:p_A asym} and Anderson, Rolen and Stoehr's criterion \cite[Theorem 1.1]{ARS}. To recall their result, let us introduce an additional definition.

\begin{df}\label{def: Good sequence}
	An integer-valued sequence $\left(a(n)\right)_{n\geq 1}$ is said to be \emph{good} if
	$$
	a(n) \sim b(n) e^{c(n)} \quad \text{as} \quad n \to \infty,
	$$
	and the following conditions are satisfied:
	\begin{enumerate}
		\item There exists an integer $h \geq 1$ such that the function $c(n)$ is $h$-differentiable and $c^{(h)}(n) \to 0$ monotonically for all large values of $n$.
		\item We have that
		$$
		\lim_{n\to+\infty} n \lvert c^{(h)}(n) \rvert = +\infty.
		$$
		\item We have that
		$$
		\lim_{n\to+\infty} \frac{D^{(h)} \log b(n)}{c^{(h)}(n)} = 0,
		$$
		where $D^{(h)}$ denotes the $h$ derivative.
	\end{enumerate}
\end{df}



The notion of a good sequence is the key to show that $p_{\bar{A}}(n)$ obeys Benford's Law, because of Anderson, Rolen and Stoehr's criterion (see, \cite{ARS}).



\begin{thm}\label{thm: Anderson}
	Good integer sequences satisfy Benford's Law in every base $b\geq2$.
\end{thm}

Now, we can finally proceed to the proof of Theorem \ref{thm:Benford}.
\begin{proof}[Proof of Theorem \ref{thm:Benford}] 
	 Theorem \ref{thm: Anderson} boils down the problem to verify the conditions from Definition \ref{def: Good sequence}. To do that, let us use Theorem \ref{thm:p_A asym}, which asserts that
	$$
	b(n) := \frac{\pi^k\prod_{i=1}^ka_i}{4\sqrt{3}\cdot6^{\frac{k}{2}}n^{\frac{k}{2}+1}}, \qquad c(n) := \pi\sqrt{\frac{2n}{3}}\qquad \text{and}\qquad h:=1.
	$$
	In such a setting, we get that
	$$
	c'(n) = \frac{\pi}{\sqrt{6n}} \to 0 \ \text{monotonically},\qquad\text{and}\qquad n\,c'(n) = \pi\sqrt{\frac{n}{6}} \to +\infty.
	$$
	In particular, it means that the conditions $(1)$ and $(2)$ (from Definition \ref{def: Good sequence}) are satisfied. We also observe that
	\begin{align*}
		\log b(n) = \log\left(\frac{\pi^k\prod_{i=1}^ka_i}{4\sqrt{3}\cdot6^{\frac{k}{2}}}\right)-\left(\frac{k}{2}+1\right)\log n
	\end{align*}
	and
	$$
	\frac{D'(\log b(n))}{c'(n)} =
	\frac{-\left(\frac{k}{2}+1\right)\cdot\frac{1}{n}}{\frac{\pi}{\sqrt{6n}}}
	= -\frac{\left(k+2\right)\sqrt{6}}{2\pi} \cdot \frac{1}{\sqrt{n}} \to 0,\qquad \text{as }n\to\infty.
	$$	
	Thus, the condition $(3)$ holds as well, which completes the proof.
\end{proof}

\section*{AI statement}
The author declares that no generative AI or AI‑assisted technologies were used in the preparation of this manuscript.

\section*{Acknowledgments}
The research was funded by the National Science Center grant \linebreak no.~2024/53/N/ST1/01538.




\begin{thebibliography}{99}


\bibitem{GA} G. Almkvist, {\it Partitions with parts in a~finite set and with parts outside a~finite set}, Experiment. Math. 11 (2002), 449--456.

\bibitem{ARS} T. Anderson, L. Rolen and R. Stoehr, {\it Benford’s law for coefficients of modular forms and partition functions}, Proc. Amer. Math. Soc. 139 (2011), 1533--1541.

\bibitem{Andrews1}
G.~E. Andrews,
\emph{The Theory of Partitions},
Encyclopedia of Mathematics and its Applications, vol.~2,
Addison--Wesley, Reading, MA, 1976;
reissued by Cambridge University Press, Cambridge, 1998.

\bibitem{Andrews2}
G.~E. Andrews and K.~Eriksson,
\emph{Integer Partitions},
Cambridge University Press, Cambridge, 2004.



\bibitem{ApostolModularFunctions}
T.~M. Apostol,
\emph{Modular Functions and Dirichlet Series in Number Theory},
2nd ed.,
Graduate Texts in Mathematics, vol.~41,
Springer, New York, 1990.

\bibitem{BringmannJenningsShafferMahlburg2021}
K.~Bringmann, C.~Jennings-Shaffer, and K.~Mahlburg,
\emph{On a Tauberian theorem of Ingham and Euler--Maclaurin summation},
The Ramanujan Journal
61 (2023), 55--86.

\bibitem{DO} K. Douglass, K. Ono, {\it The plane partition function abides by Benford’s law}, U.P. Sci. Bull., Series a 86 (2024), 123--128.

\bibitem{GVZ2026}
K.~Gajdzica, R.~Visser, and M.~Zakarczemny,
\emph{Rectangle partitions generalizing integer partitions},
Annals of Combinatorics (2026).

\bibitem{HardyRamanujan}
G.~H. Hardy and S.~Ramanujan,
\emph{Asymptotic formulae in combinatory analysis},
Proceedings of the London Mathematical Society,
Series~2, 17 (1918), 75--115.



\bibitem{Ingham1941}
A.~E. Ingham,
\emph{A Tauberian theorem for partitions},
Annals of Mathematics,
Series~2, 42 (1941), no.~5, 1075--1090.

\bibitem{Luca} F. Luca, {\it On a~Problem of Douglass and Ono for the Plane Partition Function}, Annals of Combinatorics 29 (2025), 893--903.

\bibitem{Sills}
A. V. Sills, C. W. Champ. \emph{The exponential distribution analog of the Grubbs-Weaver
method}, Communications in Statistics - Theory and Methods 49:8 (2020), 1894--1903.







\end{thebibliography}
\end{document}